\documentclass[12pt]{amsart}
\usepackage{fullpage}
\usepackage{amsmath, amssymb, amsthm, graphicx,xcolor,hyperref} 
\usepackage{tikz}
\usetikzlibrary{positioning}

\newcommand{\NN}{\mathbb{N}}
\newcommand{\RR}{\mathbb{R}}
\newcommand{\QQ}{\mathbb{Q}}
\newcommand{\ZZ}{\mathbb{Z}}
\newcommand{\G}{\operatorname{G}}
\newcommand{\PPP}{\operatorname{P}}
\newcommand{\FFF}{\mathcal{F}}

\newcommand{\pmat}[1]{\begin{pmatrix} #1 \end{pmatrix}}
\newcommand{\overto}[1]{\overset{#1}{\longrightarrow}}
\newcommand{\Perm}{\operatorname{Perm}}
\newcommand{\Sym}{\mathfrak{S}}
\newcommand{\defn}[1]{\textcolor{blue}{\emph{#1}}}
\newcommand{\defeq}{\overset{\mathrm{def}}{=}}
\newcommand{\Del}{\operatorname{Del}}
\newcommand{\qquand}{\qquad \text{and} \qquad}
\newcommand{\es}{(\;)}

\DeclareMathOperator{\kpf}{K}

\DeclareMathOperator{\CRY}{cry}

\newtheorem{proposition}{Proposition}[section]
\newtheorem{lemma}[proposition]{Lemma}
\newtheorem{corollary}[proposition]{Corollary}
\newtheorem{theorem}[proposition]{Theorem}
\theoremstyle{definition}
\newtheorem{remark}[proposition]{Remark}
\newtheorem{example}[proposition]{Example}

\title{A new way to compute values \\ of the Kostant partition functions}

\author[Lewis]{Joel B. Lewis}
\address[J. B. Lewis]{Department of Mathematics, George Washington University, Washington, DC, USA}
\email{jblewis@gwu.edu}

\author[Morales]{Alejandro H. Morales}
\address[A. H. Morales]{LACIM, D\'epartement de Mathématiques, Universit\'e du Qu\'ebec \`a Montr\'eal, Canada}
\email{morales\_borrero.alejandro@uqam.ca}

\date{December 2026}

\begin{document}

\maketitle

\begin{abstract}
The Kostant vector partition function is an important quantity that appears in the representation theory of finite-dimensional Lie algebras, as well as in algebraic and geometric combinatorics.  Its values are difficult to compute in practice.  We take advantage of a symmetry in a recursive expression for the Kostant partition function values to give a more efficient algorithm to compute it in various regimes.  In particular, we extend by several terms the sequence of counts of Tesler matrices by size and the sequence of Ehrhart polynomials of the Chan--Robbins--Yuen polytopes, among other interesting sequences.
\end{abstract}

\section{Introduction}

Let $\NN$ denote the nonnegative integers, $\{e_1, \ldots, e_n\}$ the standard basis of $\RR^n$, and for $1 \leq i < j \leq n$ let $\alpha_{ij} \defeq e_i - e_j$ denote a positive root in the root system of type $\mathrm{A}_{n - 1}$, so that the $\alpha_{ij}$ span the subspace $V \defeq \{x \in \RR^n : x_1 + \ldots + x_n = 0\}$.  Given a vector $\alpha \in V \cap \ZZ^n$, denote by $\kpf_{n - 1}(\alpha)$ the (necessarily finite) number of ways of writing $\alpha$ as an $\NN$-linear combination of the $\alpha_{ij}$. This is called the \defn{Kostant (vector) partition function} of type $\mathrm{A}_{n - 1}$; we refer to the individual expressions
\[
\alpha = \sum_{\substack{i, j:\\ 1 \leq i < j \leq n}} c_{ij} \alpha_{ij}
\]
with $c_{ij} \in \NN$ as \defn{vector partitions} of $\alpha$.  The Kostant partition function arises originally in the representation theory of finite-dimensional Lie algebras, where it appears in the Weyl character formula and formulas for important quantities like weight and tensor product multiplicities (i.e., Kostka numbers and Littlewood--Richardson coefficients) \cite[\S 24.2, \S 24.4]{Humphreys}.  Although its values are of considerable interest, they are difficult to compute in practice; for example, a na\"\i ve recursive approach to computing the value $\kpf_{n}(1, 1, \ldots, 1, -n)$ requires the computation of exponentially many (in $n$) smaller Kostant partition function values.  The main contribution of the present note is to make explicit a symmetry for a (refined) enumeration of vector partitions that has been observed implicitly in some cases.  This symmetry allows for the more efficient computation of individual values of $\kpf_n(\alpha)$ in various regimes, especially for sequences of $\alpha$s corresponding to different values of $n$ that agree on many coordinates.  For example, using our approach, we can compute values of $\kpf_{n}(1, 1, \ldots, 1, -n)$ with a computation of size only $\exp\left(C\sqrt{n}\right)$ for some constant $C$.

Our approach uses a combinatorial interpretation of the Kostant partition function in terms of a certain solitaire game.  The definition of the game and the proof of the main symmetry and resulting recursive formula are found in Section~\ref{sec:results}.  In Section~\ref{sec:applications}, we give an informal complexity analysis of this recurrence, and illustrate its utility in practice by computing new values of the Kostant partition function of combinatorial interest, including terms for the sequences $\kpf_{n}(1, 1, \ldots, 1, -n)$, counting Tesler matrices, which appear in the study of diagonal harmonics; $\kpf_{n}(n, n - 2, \ldots, 2 - n, -n)$, equal to both a dimension of a weight space of a certain Verma module and the number of lattice points in a certain reflexive flow polytope; and $\kpf_{2n - 1}(1, 1, \ldots, 1, -1, -1, \ldots, -1)$, which appears in a conjecture of N.~Williams concerning point-counting in braid varieties over finite fields.  In all cases, we extend these sequences by several terms beyond what was previously known.  We also show how our recurrence can be combined with a formula attributed to Lidskii to compute  Kostant partition values in other regimes, where the dimension $n$ is fixed but the vector $\alpha$ varies with a parameter $t$. We illustrate this by computing new terms values of the sequence of Ehrhart polynomials of Chan--Robbins--Yuen polytopes.  We end Section~\ref{sec:applications} by showing that our analysis also applies to Lusztig's $q$-analogue of the Kostant partition function.  Finally, in Section~\ref{sec:final}, we make a number of additional remarks and open questions. These remarks include in Section~\ref{sec:equiv combi models} a detailed description of the various combinatorial structures counted by $\kpf_n(\alpha)$---including generalized Tesler matrices, lattice points in certain flow polytopes, and certain juggling sequences---and the bijections between them.  Readers who are new to the combinatorics of vector partitions may wish to consult this section for additional combinatorial motivation.

\section{The recurrence}\label{sec:results}

As mentioned in the introduction, it is convenient to express vector partitions in terms of a certain solitaire game, to be played with respect to a given sequence $\alpha = (a_1, a_2, \ldots )$ of integers whose length is at least the duration of the game.\footnote{This characterization, although not the description as a game, is essentially the one used by Schmidt and Bincer \cite{SB}.  We learned about it from Drew Armstrong (private communication) in the context of Tesler matrices---see \cite[\S 2.1]{JON}. } The initial position of the game is the empty sequence $\beta^{(0)} = \es$.  For $n \geq 1$, if you are at position $\beta^{(n-1)} \in \NN^{n - 1}$, you may \defn{move} to any sequence $\beta^{(n)} \in \NN^{n}$ for which 
\begin{equation} \label{eq:transition}
0 \leq \beta^{(n)}_i \leq \beta^{(n-1)}_i \; \text{ for }\; 1 \leq i \leq n - 1 \;\text{ and }\; \sum_{i = 1}^n \beta^{(n)}_i = a_n + \sum_{i = 1}^{n - 1}\beta^{(n-1)}_i.
\end{equation}
We denote such a move by \defn{$\beta^{(n-1)} \overto{a_{n}} \beta^{(n)}$}.
For example, one possible sequence of moves (for an appropriate sequence $\alpha = (2, 1, 1, -1, \ldots)$) is
\begin{equation}\label{ex:game}
\es \overto{2} (2) \overto{1} (1, 2) \overto{1} (0, 1, 3) \overto{-1} (0, 1, 1, 1).
\end{equation}
Given a sequence $\alpha$ of integers of length at least $n$ and a vector $\beta \in \NN^n$, denote by \defn{$\G_{\alpha}(\beta)$} the number of sequences of moves
\[
\es = \beta^{(0)} \overto{a_1} \beta^{(1)} \overto{a_2} \cdots \overto{a_n} \beta^{(n)} = \beta
\]
terminating at $\beta$.  

Modulo our choice of language, it was essentially observed by Schmidt and Bincer \cite[Eq.~(4.21)]{SB}  that for any element $\alpha = (a_1, \ldots, a_n)$ of the type-$\mathrm{A}_{n - 1}$ root lattice, we have
\[
\kpf_{n - 1}(\alpha) = \G_{\alpha}( (0^n) ).
\]
Indeed, given a sequence of moves
\[
\es = \beta^{(0)} \overto{a_1} \beta^{(1)} \overto{a_2} \cdots \overto{a_n} \beta^{(n)} = (0, \ldots, 0),
\]
define for $1 \leq i \leq j \leq n$ the number
\[
c_{ij} \defeq \beta^{(j - 1)}_i - \beta^{(j)}_i \in \NN.
\]
Then one can easily check that
\begin{equation}\label{eq:root as sum}
\alpha = \sum_{1 \leq i < j \leq n} c_{ij}(e_i - e_j)
\end{equation}
is an expression for $\alpha$ as an $\NN$-linear combination of positive roots, and moreover that this correspondence is a bijection between the games counted by $\G_{\alpha}((0^n))$ and the vector partitions counted by $\kpf_{n - 1}(\alpha)$.

There is a na\"\i ve recurrence relation for computing $\G_\alpha(\beta)$, which comes by summing over all possible penultimate states of the game: if $\beta \in \NN^n$ has \defn{size} $|\beta| \defeq \beta_1 + \ldots + \beta_n$, then
\begin{equation} \label{eq: naive}
\G_\alpha(\beta) = \sum_\gamma \G_\alpha(\gamma),
\end{equation}
where the sum is over all sequences $\gamma \in \NN^{n - 1}$ of size $|\gamma| = |\beta| - a_n$.

In the discussion that follows, we will consider an \defn{integer partition} of \defn{length} $\ell$ and size $m$ to be a nonincreasing sequence $\lambda = (\lambda_1 \geq \cdots \geq \lambda_\ell \geq 0)$ of $\ell$ nonnegative integers such that $|\lambda| = m$.  In particular, in this convention the partitions $(3, 1, 0)$ and $(3, 1)$ are different partitions of $4$, the first having length $3$ and the second having length $2$.  Given any sequence $\lambda$, let \defn{$\Perm(\lambda)$} denote the set of all permutations of $\lambda$.
The following invariance property was implicitly observed in \cite[Proof of Theorem 1]{CRY} in the particular case that $a = 0$.
\begin{lemma}\label{lem:invariant}
Suppose that $a, \ell, m$ are nonnegative integers, $\mu$ is a partition of $m$ of length $\ell$, $\lambda$ is a partition of $m + a$ of length $\ell + 1$, and $\beta, \gamma \in \Perm(\mu)$.  Then the number of moves from $\beta$ to some element of $\Perm(\lambda)$ is the same as the number of moves from $\gamma$ to some element of $\Perm(\lambda)$.  In symbols,
\[
\# \{\delta \in \Perm(\lambda): \beta \overto{a} \delta \text{ is a move}\}
 = 
 \# \{\delta \in \Perm(\lambda): \gamma \overto{a} \delta \text{ is a move}\}.
\]
\end{lemma}
\begin{proof}
Choose a permutation $w$ in the symmetric group $\Sym_\ell$ for which $\beta_i = \gamma_{w(i)}$ for $i = 1, \ldots, \ell$.  Then $\gamma \overto{a} \delta$ if and only if $\beta \overto{a} (\delta_{w(1)}, \ldots, \delta_{w(\ell)}, \delta_{\ell + 1})$.  This provides the necessary bijection.
\end{proof}

We next give a formula for the quantity that appears on both sides of the equality in Lemma~\ref{lem:invariant}.  In order to do that, we introduce some further notation.
Given a partition $\lambda$ of length $\ell$, let \defn{$m_i(\lambda)$} denote the multiplicity of part $i$ in $\lambda$.  Thus $\sum_{i \geq 0} m_i(\lambda) = \ell$ by definition.  Further,  
we define the following quantities:
\[
A_\lambda \defeq m_0(\lambda)! \cdot m_1(\lambda)! \cdots \qquad \left( = \frac{\ell!}{\# \Perm(\lambda)} \right)
\]
is the number of permutations in $\Sym_\ell$ that fix $\lambda$, and
\[
M_i(\lambda) \defeq m_0(\lambda) + m_1(\lambda) + \dots + m_i(\lambda)  \qquad \left(= n + 1 - \lambda'_i\right)
\]
is the number of parts of $\lambda$ of size at most $i$.  Finally, let \defn{$\Del(\lambda)$} be the set of partitions that arise by deleting a single part from $\lambda$.
\begin{example}
For $\lambda = (3, 3, 1, 0, 0)$, we have
$m_0(\lambda) = m_3(\lambda) = 2$, $m_1(\lambda) = 1$, and $m_i(\lambda) = 0$ for all other $i$; $A_\lambda = 4$; $M_0(\lambda) = 2$, $M_1(\lambda) = M_2(\lambda) = 3$, and $M_i(\lambda) = 5$ for all $i \geq 3$; and $\Del(\lambda) = \{(3, 1, 0, 0), (3, 3, 0, 0), (3, 3, 1, 0)\}$.
\end{example}

We next give the main formula to calculate the number of moves from a partition $\mu$ to a permutation of a (fixed) partition $\lambda$.  

\begin{theorem}\label{thm:number of steps}
Suppose that $a, \ell, m$ are nonnegative integers, $\mu$ is a partition of $m$ of length $\ell$, and $\lambda$ is a partition of $m + a$ of length $\ell + 1$.  Then the number of moves from $\mu$ to some element of $\Perm(\lambda)$ is

\[
\# \{\gamma \in \Perm(\lambda): \mu \overto{a} \gamma \text{ is a move}\} = 
\sum_{\nu \in \Del(\lambda)} \frac{1}{A_\nu} \prod_{i = 0}^{\ell - 1} \big( M_{\mu_{\ell - i}}(\nu) - i \big).
\]
\end{theorem}
\begin{proof}
Consider any two partitions $\mu$ and $\nu$ of length $\ell$.  We claim that the number of permutations $w \in \Sym_\ell$ such that $\nu_{w(i)} \leq \mu_i$ for $i = 1, \ldots, \ell$ is 
\begin{equation}\label{eq:multiplicity product}
\prod_{i = 0}^{\ell - 1} \big( M_{\mu_{\ell - i}}(\nu) - i \big).
\end{equation}
Indeed, we can construct such permutations entry-by-entry, beginning from $w(\ell)$ and working our way up to $w(1)$.  The number of entries of $\nu$ that are smaller than or equal to $\mu_\ell$ is $m_0(\nu) + m_1(\nu) + \dots + m_{\mu_\ell}(\nu) = M_{\mu_\ell}(\nu)$.  If this number is $0$ then no such permutations exist and also \eqref{eq:multiplicity product} gives $0$, so the result holds.  Otherwise, every such permutation must have $w(\ell)$ among the indices of these $M_{\mu_\ell}(\nu)$ values; we choose one arbitrarily.  Now consider the value of $w(\ell - 1)$.  As in the previous case, the number of entries of $\nu$ that are smaller than or equal to $\mu_{\ell - 1}$ is $M_{\mu_{\ell - 1}}(\nu)$.  Since $\nu_{w(\ell)} \leq \mu_{\ell} \leq \mu_{\ell - 1}$, the index of one of these values is already assigned as $w(\ell)$; thus, the value of $w(\ell - 1)$ must be chosen among the remaining $M_{\mu_{\ell - 1}}(\nu) - 1$ possibilities.  As before, if this number is $0$, then no such $w$ exists, and also \eqref{eq:multiplicity product} gives $0$, so the result holds.  Otherwise, this number is positive, and we choose one of these $M_{\mu_{\ell - 1}}(\nu) - 1$ indices for $w(\ell - 1)$ arbitrarily.  This procedure continues in the same way: once the values $w(\ell)$, \ldots, $w(\ell - k + 1)$ are chosen so that $\nu_{w(\ell - i)} \leq \mu_{\ell - i}$ for $i = 0, \ldots, k - 1$ and regardless of the specific choices made, there are $M_{\mu_{\ell - k}}(\nu) - k$ options for $w(\ell - k)$ for which $\nu_{w(\ell - k)} \leq \mu_{\ell - k}$, and we can choose one arbitrarily.  One of the factors is $0$ if and only if no rearrangement of $\nu$ satisfies the desired inequality; otherwise, we find that the number of the sought permutations is exactly the quantity in \eqref{eq:multiplicity product}, as claimed.

Now let us consider $\mu, \lambda$ as in the theorem statement.  Given a sequence $\gamma = (\gamma_1, \ldots, \gamma_{\ell + 1}) \in \Perm(\lambda)$, let $\gamma^- \defeq (\gamma_1, \ldots, \gamma_\ell)$ be the result of deleting the last entry.  The map $\gamma \mapsto \gamma^{-}$ is obviously a bijection 
\begin{equation}
\label{eq:disjoint union}
\Perm(\lambda) \overset{\sim}{\longrightarrow}
\bigsqcup_{\nu \in \Del(\lambda)} \Perm(\nu),
\end{equation}
where we use $\sqcup$ to emphasize that the union is disjoint.  Moreover, for any $\gamma \in \Perm(\lambda)$, we have that $\mu \overto{a} \gamma$ is a move if and only if $\gamma^{-}_i \leq \mu_i$ for $i = 1, \dots, \ell$.  Therefore, for each $\nu \in \Del(\lambda)$, we have by the argument in the previous paragraph that there are $\prod_{i = 0}^{\ell - 1} \big( M_{\mu_{\ell - i}}(\nu) - i \big)$ permutations $w \in \Sym_\ell$ for which $\gamma = \big(\nu_{w(1)}, \ldots, \nu_{w(\ell)}, |\lambda| - |\nu|\big)$ satisfies $\mu \overto{a} \gamma$.  In this construction, each sequence $\gamma$ is associated to precisely $A_\nu$ permutations (the number of permutations of $\nu$ that permute equal entries among themselves); therefore the number of distinct sequences $\gamma$ for which $\gamma^- \in \Perm(\nu)$ and $\mu \overto{a} \gamma$ is a move is precisely $\frac{1}{A_\nu}\prod_{i = 0}^{\ell - 1} \big( M_{\mu_{\ell - i}}(\nu) - i \big)$.  The claimed statement follows immediately from combining this with the disjoint union decomposition \eqref{eq:disjoint union}.
\end{proof}

\begin{remark}
In the case $a = 0$, the numbers appearing in Theorem~\ref{thm:number of steps} are precisely the entries of the matrix considered in \cite[proof of Thm.~1]{CRY} and called $M$ there.  For more comments on this matrix, see Section~\ref{sec:CRY-matrix} below.
\end{remark}

With the preceding results in hand, our final recursion is almost immediate.  Given an integer vector $\alpha = (a_1, a_2, \ldots)$ and a partition $\lambda$ of length $\ell$ and size $a_1 + \dots + a_\ell$, define 
\[
\PPP_{\alpha}(\lambda) \defeq \sum_{\gamma \in \Perm(\lambda)} \G_{\alpha}(\gamma)
\]
to be the number of games that end at any permutation of $\lambda$.

\begin{corollary} \label{cor: main recurrence kpf}
For a partition $\lambda$ of length $\ell + 1$ and $\alpha=(a_1,a_2,\ldots)$, we have
\[
\PPP_{\alpha}(\lambda) = \sum_{\mu} \PPP_{\alpha}(\mu) \cdot \sum_{\nu \in \Del(\lambda)} \frac{1}{A_\nu} \prod_{i = 0}^{\ell - 1} \big( M_{\mu_{\ell - i}}(\nu) - i \big),
\]
where the outer sum is over all partitions $\mu$ of length $\ell$ and size $a_1 + \dots + a_{\ell}$.   
\end{corollary}
\begin{proof}
Every game $\es \overto{a_1} \dots \overto{a_{\ell + 1}} \gamma$ for $\gamma \in \Perm(\lambda)$ has a penultimate step $\beta$.  This $\beta$ is a permutation of some partition $\mu$ of length $\ell$ and size $a_1 + \dots + a_{\ell}$.  By Lemma~\ref{lem:invariant} and Theorem~\ref{thm:number of steps}, for each $\beta \in \Perm(\mu)$, the number of games with penultimate step $\beta$ is
\[
\G_{\alpha}(\beta) \cdot 
\sum_{\nu \in \Del(\lambda)} \frac{1}{A_\nu} \prod_{i = 0}^{\ell - 1} \big( M_{\mu_{\ell - i}}(\nu) - i \big),
\]
where the second factor depends on $\mu$ but not on $\beta$.  Therefore, summing over all $\beta \in \Perm(\mu)$, we have that the number of games whose penultimate step is some permutation of $\mu$ is
\[
\PPP_{\alpha}(\mu) \cdot \sum_{\nu \in \Del(\lambda)} \frac{1}{A_\nu} \prod_{i = 0}^{\ell - 1} \big( M_{\mu_{\ell - i}}(\nu) - i \big),
\]
and summing over all possible $\mu$ gives the result.
\end{proof}

The formula of Corollary~\ref{cor: main recurrence kpf} can be rephrased as a non-recursive formula for $\kpf_n(\beta)$. 

\begin{corollary} \label{cor:iterating main prop}
For any $\beta = (b_1, \ldots, b_{n + 1}) \in V \cap \ZZ^{n + 1}$, we have
\begin{equation}\label{eq:product form}
\kpf_{n}(\beta) = \PPP_\beta((0^{n + 1})) = \sum_{(\varnothing = \mu^{(0)}, \mu^{(1)}, \ldots, \mu^{(n)})} \prod_{j = 1}^n f(\mu^{(j - 1)}, \mu^{(j)})
\end{equation}
where the sum is over chains of partitions such that $\mu^{(j)}$ has length $j$ and size $b_1 + \ldots + b_j$, and
\[
f(\mu^{(j - 1)}, \mu^{(j)}) \defeq \sum_{\nu \in \Del(\mu^{(j)})} \frac{1}{A_\nu} \prod_{i = 0}^{j - 1} \big( M_{\mu^{(i - 1)}_{j - i}}(\nu) - i \big).
\]
\end{corollary}
\begin{proof}
First, we claim that
\[
\kpf_n(\beta) = \G_\beta((0^{n + 1})) = \PPP_\beta((0^{n + 1})) = \sum_{\substack{\mu = (\mu_1, \ldots, \mu_{\ell}) : \\ |\mu| = b_1 + \ldots + b_\ell}} \PPP_\beta(\mu).
\]
The first of these equalities was explained at the beginning of this section, and the second follows by definition of $\PPP$ because there is only one permutation of the zero partition $(0^{n + 1})$.  The third follows from Corollary~\ref{cor: main recurrence kpf}, since in this case the inner sum has only one term $\nu = (0^n)$, in this term $1/{A_\nu} = 1/n!$, and for all $i$ we have $M_{\mu_{n - i}}((0^n)) = n$ and so  $\prod_{i = 0}^{n - 1} \big( M_{\mu_{n - i}}(\nu) - i \big) = n!$.

To complete the proof, all that is needed is a straightforward inductive argument for the values of $\PPP_\alpha(\lambda)$ that comes from iterating the result of Corollary~\ref{cor: main recurrence kpf}.
\end{proof}

\begin{example}\label{eg:11-1}
We illustrate a small hand computation of the Kostant partition function value 
\[
\kpf_{3}(\alpha) = \G_{\alpha}( (0^{4})) = \PPP_{\alpha}( (0^{4}))
\]
for $\alpha = (1, 1, -1, -1)$.

An implementation of the na\"\i ve recursive computation of $\G_{(1, 1, -1, -1)}( (0^{4}))$ goes as follows: construct the directed graph 
\begin{center}
\begin{tikzpicture}[
    >=stealth,scale=0.8]
]

\node (e) at (0,0) {$\es$};
\node (a) at (2,0) {$(1)$};

\node (b) at (4,2) {$(1,1)$};
\node (c) at (4,-2) {$(0,2)$};

\node (d1) at (7,2) {$(1,0,0)$};
\node (d2) at (7,0) {$(0,1,0)$};
\node (d3) at (7,-2) {$(0,0,1)$};

\node (f) at (10,0) {$(0^4)$};

\draw[->] (e) -- (a);

\draw[->] (a) -- (b);
\draw[->] (a) -- (c);

\draw[->] (b) -- (d1);
\draw[->] (b) -- (d2);
\draw[->] (b) -- (d3);

\draw[->] (c) -- (d2);
\draw[->] (c) -- (d3);

\draw[->] (d1) -- (f);
\draw[->] (d2) -- (f);
\draw[->] (d3) -- (f);

\end{tikzpicture}
\end{center}
whose vertices are all possible game positions, with a directed edge between two positions if there is a move that goes from one to the other.  Then $\G_{(1, 1, -1, -1)}( (0^{4})) = 5$ is the number of paths from the initial vertex $\es$ to the terminal vertex $(0^4)$ in this digraph.

The recursive computation of $\PPP_{(1, 1, -1, -1)}( (0^{4}))$ is modeled by the (smaller, edge-weighted) graph
\begin{center}
    \begin{tikzpicture}[
    >=stealth,
    scale=0.8
]

\node (e) {$\es$};
\node (a) [right=of e] {$(1)$};
\node (b) [above right=of a] {$(1,1)$};
\node (c) [below right=of a] {$(2,0)$};
\node (d) [below right=of b] {$(1,0,0)$};
\node (f) [right=of d] {$(0^4)$};

\draw[->] (e) --node[above] {$1$} (a);

\draw[->] (a) -- node[above left] {$1$} (b);
\draw[->] (a) -- node[below left] {$1$} (c);

\draw[->] (b) -- node[above right] {$3$} (d);
\draw[->] (c) -- node[below right] {$2$} (d);

\draw[->] (d) -- node[above] {$1$} (f);

\end{tikzpicture}
\end{center}
whose vertices are the nonincreasing rearrangements of the possible positions of the game, and whose edge-weights are the numbers computed in Theorem~\ref{thm:number of steps}.  In particular, the edge-weight on the edge $\mu = (1, 1) \to \lambda = (1, 0, 0)$ comes from applying Theorem~\ref{thm:number of steps} as follows: we have $\ell = 2$ and $\Del(\lambda) = \{(1, 0), (0, 0)\}$; the contribution to the sum coming from 
$\nu = (1, 0)$ is
\[
\frac{1}{A_\nu} \prod_{i = 0}^{\ell - 1} \big( M_{\mu_{\ell - i}}(\nu) - i \big) = \frac{1}{1 \cdot 1} \cdot M_{1}(\nu) \cdot (M_{1}(\nu) - 1) = \frac{1}{1} \cdot 2 \cdot (2 - 1) = 2,
\]
while the contribution coming from $\nu = (0, 0)$ is
\[
\frac{1}{A_\nu} \prod_{i = 0}^{\ell - 1} \big( M_{\mu_{\ell - i}}(\nu) - i \big) = \frac{1}{2} \cdot M_{1}(\nu) \cdot (M_{1}(\nu) - 1) = \frac{1}{2} \cdot 2 \cdot (2 - 1) = 1,
\]
and so the total edge-weight is $f((1^2), (1, 0^2)) = 2 + 1$.
Similarly, for the edge-weight on the edge $\mu = (2, 0) \to \lambda = (1, 0, 0)$, the contribution to the sum coming from $\nu = (1, 0)$ is
\[
\frac{1}{A_\nu} \prod_{i = 0}^{\ell - 1} \big( M_{\mu_{\ell - i}}(\nu) - i \big) = \frac{1}{1 \cdot 1} \cdot M_{0}(\nu) \cdot (M_{2}(\nu) - 1) = 1 \cdot 1 \cdot (2 - 1) = 1,
\]
while the contribution coming from $\nu = (0, 0)$ is
\[
\frac{1}{A_\nu} \prod_{i = 0}^{\ell - 1} \big( M_{\mu_{\ell - i}}(\nu) - i \big) = \frac{1}{2} \cdot M_{0}(\nu) \cdot (M_{2}(\nu) - 1) = \frac{1}{2} \cdot 2 \cdot (2 - 1) = 1,
\]
and the total edge-weight is $f((2, 0), (1, 0^2)) = 1 + 1$.  The formula in Corollary~\ref{cor:iterating main prop} expresses $\kpf_3((1, 1, -1, -1))$ as the sum $1 \cdot 1 \cdot 3 \cdot 1 + 1\cdot 1 \cdot 2 \cdot 1$ of the products of edge-weights over paths in the condensed graph.
\end{example}

\section{Applications}
\label{sec:applications}

In this section we first give an informal complexity analysis of our algorithm, illustrate its use in computing new terms of (hard) combinatorial sequences, and give two further applications: the computation of certain Ehrhart polynomials that can be encoded in terms of Kostant partition functions, and a $q$-analogue of $\kpf_n$.

\subsection{Informal complexity analysis} \label{sec:complexity}

The na\"\i ve recurrence for $\kpf_n(\alpha) = \G_\alpha((0^{n+1}))$ computes it as a double sum where the outer sum is over compositions (i.e., sequences of nonnegative integers) of length $n$ and size $a_1+\cdots+a_n$.  By comparison, thanks to the symmetry of Lemma~\ref{lem:invariant}, the recurrence in Corollary~\ref{cor: main recurrence kpf} expresses the Kostant partition function $\kpf_n(\alpha)=\PPP_{\alpha}((0^{n+1}))$ as a double sum where the outer sum is over  {\em integer partitions} $\mu$ of length $n$ and size $a_1+\cdots+a_n$.  For a concrete example of how much improvement this yields, we consider the case $\kpf_{n}(1,\ldots,1,-n)$ (enumerating Tesler matrices---see Section~\ref{sec:equiv combi models}).

It follows from \eqref{eq:transition} and induction on $n$ that, in the na\"\i ve recursive computation of the values $\kpf_{n}(1,\ldots,1,-n)$, the possible penultimate states are all compositions $\beta=(\beta_1,\ldots,\beta_n)$ of $n$ with $\beta_1+\cdots + \beta_i \leq i$ (and more generally for $\kpf_n(\alpha)$, such that $\beta_1+\cdots + \beta_i \leq a_1+\cdots + a_i$; see also \cite[Prop.~7.3]{LeakeMorales}). Such compositions are one of the many objects counted by the Catalan numbers $C_n =\frac{1}{n+1}\binom{2n}{n} \sim 4^n/(n^{3/2}\sqrt{\pi})$ (see \cite[Ch.~2, Examples 78, 86]{StanleyCat}). Thus, there are exponentially many penultimate states. 
By comparison, in the computation of the same value by Corollary~\ref{cor: main recurrence kpf}, the number of penultimate states for this case is the number $p(n) \sim  e^{\pi\sqrt{2n/3}}/({4n\sqrt{3}})$ of partitions of $n$, thus there are subexponentially many penultimate states.

This example is representative of the reduction in the number of states considered using the grouping of states in Corollary~\ref{cor: main recurrence kpf} compared to the naïve recurrence.  In the next section, we illustrate this advantage in practice by computing many new values of $\kpf_n(\alpha)$ for particular interesting $n, \alpha$.

\subsection{New computations of particular values} \label{sec: new terms}

Using the recurrence in Corollary~\ref{cor: main recurrence kpf}, we have been able to compute a number of new values of $\kpf_n(\alpha)$ for particular interesting choices of $\alpha$.  We describe these below.

\subsubsection{Tesler matrices}

When $\alpha=(1,\ldots,1,-n)$, the number $\kpf_{n}(\alpha)$ is the number of $n\times n$ {\em Tesler matrices} \cite[\href{https://oeis.org/A008608}{A008608}]{oeis} (see Section~\ref{sec:equiv combi models}). According to the history of the OEIS sequence and a personal communication from Jay Pantone, values of this sequence were known for $n \leq 23$ using a dynamic program based on the na\"\i ve recurrence \eqref{eq: naive}. Using our recurrence in Corollary~\ref{cor: main recurrence kpf} implemented in C++, we were able to compute up to $n=39$ using a personal computer and up to $n = 50$  on a computer cluster using 8 cores, 0.5GB of memory, and 28h of running time.  The first few terms of the sequence are
\[
 (\kpf_n(1,\ldots,1,-n))_{n=1}^{10}: \quad 1,  2,  7, 40, 357, 4820, 96030,2766572,113300265, 6499477726
 \]
while the term $\kpf_{50}(1,\ldots,1,-50)$ is the 167-digit integer
\begin{gather*}9066909313696981847023033537581895615133191066471588667758084656\text{-}\\
3786877280558687923829933486116210642886617254334
762292830855107\text{-}\\
\hspace{2.2in} 718711329749309928565653483294593164080.
\end{gather*}
For asymptotics of this sequence, see \cite[Thm.~37]{Balashov_Bulavenko_Molybog_2026}.

\subsubsection{The sum of all positive roots } \label{case 2rho}

Let $\alpha=2\rho_n\defeq\sum_{1\leq i<j\leq n+1} e_i-e_j$ be the sum of all the type-$\mathrm{A}_{n}$ positive roots; for $n = 1, 2, 3, \ldots$ these are $(1,-1), (2,0,-2), (3,1,-1,-3),\ldots$. The value $\kpf_{n}(2\rho_n)$ is the dimension of the zero weight space of a certain
Verma module \cite[\S 1.4]{Humphreys2}, and is also the number of lattice points of the \emph{reflexive flow polytope} of the complete graph (see Section~\ref{sec:equiv combi models}). The sequence $(\kpf_n(2\rho_n))$ \cite[\href{https://oeis.org/A214808}{A214808}]{oeis} was known for $n \leq 6$. With the recurrence in Corollary~\ref{cor: main recurrence kpf} we were able to compute $n=7, \ldots, 14$  using a personal computer and the terms $n=15, 16$ on a computer cluster with 16 cores, using 2GB of memory and 26h running time:
\begin{multline*}
 (\kpf_n(2\rho))_{n=1}^{16}: \quad 
1, 3,26,898,
128826,
82462230,
244868962698,
3481404811793685,
\ldots, \\
141300301119765833046482480687829928135430100309725628457754952135039730943.
\end{multline*}

\subsubsection{The middle fundamental weight}

In type $\mathrm{A}_{2n - 1}$, the middle \emph{fundamental weight} $\lambda_n$ belongs to the $\RR_{\geq 0}$-span of the positive roots, and
\[
2 \lambda_n = \sum_{i=1}^n (e_i-e_{i+n})=(1, \ldots, 1, -1, \ldots, -1)
\]
belongs to the root lattice.  The vector partitions of $2\lambda_n$, of which there are  $\kpf_{2n - 1}(2\lambda_n)$, appear in a conjecture of Nathan Williams \cite[Conj.~5.11, Ch.~7]{OPAC} related to counting points of {\em braid varieties} over finite fields. In the process of verifying this conjecture empirically, Williams computed the first five values of this partition function.  With our implementation of the recurrence in Corollary~\ref{cor: main recurrence kpf}, we computed the values up to $n=39$ on a personal computer and $n=40$ on a computer cluster using 8  cores, 0.2GB of memory, and 2h running time.  
The first few values are
\[
 (\kpf_{2n - 1}(2\lambda_n))_{n=1}^{8}: \quad 
1,5,86,4274,550919,170601005, 119675014394
, 181396929232767
\]
while for $n = 40$ the value $\kpf_{2n - 1}(2\lambda_n)$ is the $494$-digit integer
\begin{multline*}
\,\,\,39833741657576042907160761716759850256096884769136627287202366871365424985\text{-} \\
88942797805018719386701907069416163830819827696151923149833166714874188192\text{-} \\ 24852255959037204613055668637279566004064964163714479748696108132578178975\text{-} \\ 95954334566252468978559863845325338812346046338150256376191775173815674952\text{-} \\ 57893922840587156717322452101438383515465842688709213454678463246327691251\text{-} \\ 58832188423309475489160344660129536661592892722410514070541014756056589751\text{-} \\ 84157417881020078207143538789455798768920119874886.
\end{multline*}

\subsection{Ehrhart polynomial of the CRY polytope via the Lidskii formula}
\label{ssec:CRY}

As explained in Section~\ref{sec:complexity}, the recurrence for $\kpf_n(\alpha)$ given in Section~\ref{sec:results} is much better than the na\"\i ve recurrence for computing particular values, or for computing sequences of values where $\alpha$ is essentially fixed as $n$ grows.  However, there are other domains on which one might seek to compute a sequence of Kostant partition function values, such as when $n$ is fixed but $\alpha$ varies.  For example, fixing $n$ and thinking of $t$ as a nonnegative integer variable, the expression $\kpf_n(t,0,\ldots,0,-t)$ is precisely the \emph{Ehrhart polynomial} of the $n$th \emph{Chan--Robbins--Yuen (CRY) polytope} \cite{CRY}. This polytope is the \emph{flow polytope} of the complete graph with $n$ vertices and net flow $\alpha=(1,0,\ldots,0,-1)$---see Section~\ref{sec:equiv combi models} for definitions of all these objects.  Up to a factor of $\binom{n}{2}!$, the leading coefficient of this polynomial, which is also the volume of the CRY polytope, is the product of consecutive Catalan numbers \cite{zeilberger}.  There is no known closed formula for $\kpf_n(t,0,\ldots,0,-t)$; as far as the present authors know, these polynomials were previously known explicitly only for $n \leq 13$ \cite{crydata}, computed using the {\tt Maple} implementation of the algorithm for $\kpf_n(\alpha)$ in \cite{BBCV}.  These calculations suggest it has nonnegative coefficients in $t$, but this is also open \cite{LiuSurvey,crydata}.  We now describe how to build on the ideas of Section~\ref{sec:results} to push the calculation of these polynomials further.

We begin with a formula for the Kostant partition function that is attributed to Lidskii and was proved in \cite[Prop.~39]{BaldoniVergne} (see also \cite{MeszarosMorales,LiuSurvey}). It applies to the case where all but the last component of $\alpha$ are nonnegative. In what follows, we denote by $\delta_n$ the \defn{staircase partition} $\delta_n \defeq (n-1,n-2,\ldots,1,0)$.

\begin{theorem}[Lidskii formula] \label{thm:lidskii}
Let $\alpha=(a_1,\ldots,a_{n},-\sum_i a_i)$ where each $a_i \in \NN$. Then the numbers $\kpf_n(\alpha)$ satisfy 
\begin{equation} \label{eq: lidskii lattice points1}
    \kpf_n(\alpha) = \sum_{\gamma} \binom{a_1+n-1}{c_1} \binom{a_2+n-2}{c_2}\cdots \binom{a_{n-1}+1}{c_{n-1}} 
    \cdot \kpf_{n-1}(\gamma-\delta_n),  
\end{equation}
where the sum is over weak compositions $\gamma=(c_1,\ldots,c_{n})$ of $\binom{n}{2}$. 
\end{theorem}
\begin{remark}
Many terms in the sum \eqref{eq: lidskii lattice points1} may be $0$.  This can happen because some binomial coefficient in the product is $0$, or because $\gamma - \delta_n$ does not lie in the $\NN$-span of the positive roots (e.g., if $c_n > 0$), so that the Kostant partition function value $\kpf_{n - 1}(\gamma - \delta_n)$ is $0$.  In particular, by \cite[Prop.~6.4]{LeakeMorales}, a weak composition $\gamma=(c_1,\ldots,c_{n})$ of $\binom{n}{2}$ satisfies $\binom{a_1+n-1}{c_1} \binom{a_2+n-2}{c_2}\cdots \binom{a_{n}}{c_{n}} \cdot \kpf_{n - 1}(\gamma-\delta_n)>0$ if and only if  $c_i \leq a_i+n-i-1$ for $i=1,\ldots,n$ and $\gamma \unrhd \delta_n$, where $(\alpha_1,\ldots,\alpha_n) \unrhd  (\beta_1,\ldots,\beta_n)$ denotes \defn{dominance order}: $\alpha_1+\cdots+\alpha_i \geq \beta_1+\cdots + \beta_i$ for $i = 1, \ldots, n$.
\end{remark}
\begin{example}
Using the formula \eqref{eq: lidskii lattice points1}, we have
\begin{multline*}
\kpf_4(1,1,1,1,-4) =  \binom{4}{3}\binom{3}{2}\binom{2}{1}\kpf_3(0,0,0,0) + \binom{4}{3}\binom{3}{3}\binom{2}{0}\kpf_3(0,1,-1,0) + \\
 \binom{4}{4}\binom{3}{1}\binom{2}{1}\kpf_3(1,-1,0,0) + \binom{4}{4}\binom{3}{2}\binom{2}{0}\kpf_3(1,0,-1,0)\\
 = 24\cdot 1 + 4\cdot 1  + 6\cdot 1 + 3\cdot 2=40,
\end{multline*}
where we only write down the nonzero terms of the sum.
\end{example}

Suppose now that $\alpha$ is any vector meeting the hypotheses of Theorem~\ref{thm:lidskii}.  On the right side of \eqref{eq: lidskii lattice points1}, we can substitute the Kostant partition function values from the formula \eqref{eq:product form} in Corollary~\ref{cor:iterating main prop} and swap the order of the sums to get
\begin{align*}
\kpf_n(\alpha) & = \sum_{\gamma} \prod_{j = 1}^{n-1} \binom{a_j+n-j}{c_j} \sum_{\substack{(\varnothing = \mu^{(0)}, \mu^{(1)}, \ldots, \mu^{(n-1)}): \\ |\mu^{(i)}| - |\mu^{(i - 1)}| = c_i - n + i}} \prod_{j = 1}^{n-1} f(\mu^{(j - 1)}, \mu^{(j)}) \\
& = \sum_{(\varnothing = \mu^{(0)}, \mu^{(1)}, \ldots, \mu^{(n-1)})} \prod_{j = 1}^{n-1} \binom{a_j+n-j}{n - j + |\mu^{(j)}| - |\mu^{(j - 1)}|} f(\mu^{(j - 1)}, \mu^{(j)}),
\end{align*}
where the sum is over chains $(\varnothing = \mu^{(0)}, \mu^{(1)}, \ldots, \mu^{(n-1)})$ of partitions such that $\mu^{(j)}$ has length $j$ and size at most $\binom{n-j}{2}$, 
and also $|\mu^{(j-1)}| - |\mu^{(j)}| \leq n-j$ for all $j$.

We now consider the CRY case, where $a_1=t$ and $a_2=\cdots = a_{n-1}=0$. Since $f(\varnothing, \mu) = 1$ for all partitions $\mu$ of length $1$, pulling out the first factor and using the symmetry of binomial coefficients, the last displayed equation can be written 
\begin{equation}
\label{eq: 1st step reduction Lidskii DP CRY}
\kpf_n(t, 0, \ldots, 0, -t) = \sum_{(\mu^{(1)}, \ldots, \mu^{(n-1)})} \binom{t + n - 1}{n - 1 + |\mu^{(1)}|} \prod_{j = 2}^{n-1} \binom{n-j}{|\mu^{(j - 1)}| - |\mu^{(j)}|} f(\mu^{(j - 1)}, \mu^{(j)}), 
\end{equation}
where the sum is over chains of partitions for which $|\mu^{(j)}| \leq \binom{n - j}{2}$ for all $j$ and $ 0 \leq |\mu^{(j - 1)}|-|\mu^{(j)}| \leq n - j$ for $j=2,\ldots,n-1$. 

Define auxiliary functions
\[
\phi(\mu^{(i)}; n) \defeq 
\sum_{(\mu^{(i + 1)}, \ldots, \mu^{(n-1)})} \prod_{j = i + 1}^{n-1} \binom{n-j}{|\mu^{(j - 1)}| - |\mu^{(j)}|} f(\mu^{(j - 1)}, \mu^{(j)}),
\]

where the sum is over chains of partitions such that $|\mu^{(j)}| \leq \binom{n - j}{2}$ for all $j$
.  Then splitting \eqref{eq: 1st step reduction Lidskii DP CRY} into two sums, one over $\mu^{(1)}=(k)$ and the other over chains $(\mu^{(2)},\ldots,\mu^{(n-1)})$,  gives
\begin{equation} \label{eq: kappa expression ehrhart theory}
\kpf_n(t,0,\ldots,0,-t)=\sum_{k=0}^{\binom{n-1}{2}} \binom{t+n-1}{n-1+k}  \cdot \phi((k); n).
\end{equation} 
We thus obtain an expression for the Ehrhart polynomial of the CRY polytope in the polynomial basis $\left\{\binom{t+n-1}{n-1+k}\right\}_k$ where the coefficients are nonnegative.  Furthermore, the values of $\phi(\mu^{(i)}; n)$ are straightforward to compute via dynamical programming, beginning with the largest index $i = n - 1$ (corresponding to a sum of depth $1$): we have $\phi(\mu^{(n - 1)}; n) = 1$ and 
\[
\phi(\mu^{(i)}; n) = \sum_{\mu^{(i+1)}}  \binom{n - i - 1}{|\mu^{(i)}| - |\mu^{(i + 1)}|} f(\mu^{(i)}, \mu^{(i + 1)}) \cdot \phi(\mu^{(i + 1)}; n),
\]
where the sum is over all partitions $\mu^{(i + 1)}$ of size at most $\binom{n - i - 1}{2}$.

Implementing this approach, we were able to compute $\kpf_n(t,0,\ldots,0,-t)$ for $n=1,\ldots,20$ on a computer cluster using sixteen cores, 7 GB of memory, and 4d7h of computation time. 

\begin{remark}
The coefficients $\phi_k \defeq \phi((k);n)$ can be obtained from the Ehrhart polynomial as follows. 
The {\em Ehrhart series} of the CRY polytope is  $$1+\sum_{t\geq 1} \kpf_n(t,0,\ldots,0,-t) z^t = \frac{h^*_n(z)}{(1-z)^{\binom{n}{2}+1}},$$ where the numerator $h^*_n(z) \in \NN[z]$ is the {\em $h^*$-polynomial} of the CRY polytope (\cite[Ch. 10]{CCD}). Then the relation \eqref{eq: kappa expression ehrhart theory} is equivalent to
\begin{equation} \label{eq: kappa change of basis}
h^*_n(z) = \sum_{k=0}^{\binom{n-1}{2}} \phi_k\cdot z^k(1-z)^{\binom{n-1}{2}-k}.
\end{equation}
\end{remark}

\begin{example} \label{ex:ehrCRY3}

For $n=4$, we have 
\begin{align*}
\kpf_4(t,0,0,0,-t) &=\phi_0\binom{t+3}{3}  +  \phi_1\binom{t+3}{4} + \phi_2\binom{t+3}{5} + \phi_3 \binom{t+3}{6}\\
&=\binom{t+3}{3} + 4 \binom{t+3}{4} + 5\binom{t+3}{5} + 2 \binom{t+3}{6},
\end{align*}
and so $h^*_4(z) = (1-z)^3+4z(1-z)^2+5z^2(1-z)^1+2z^3=1+z$.
\end{example}

\begin{remark} \label{rmk: vol CRY}
From Ehrhart theory, the leading coefficient in $t$ of  $\kpf_{n+1}(t,0,\ldots,0,-t)$ is the volume of the CRY polytope. We can read off this leading coefficient in the case $\alpha=(t,0,\ldots,0,-t)$ from the Lidskii formula \eqref{eq: lidskii lattice points1} to be $\kpf_{n-1}(\binom{n-1}{2},-n+2,\ldots,-1)/\binom{n}{2}!$, coming uniquely from the summand indexed by $\gamma=(\binom{n}{2},0, \ldots,0)$. Zeilberger \cite{zeilberger} computed the Kostant partition function in the numerator to be the product of the consecutive Catalan numbers $C_1\cdots C_{n-2}$ where $C_i=\frac{1}{i+1}\binom{2i}{i}$. 
\end{remark}

\subsection{A \texorpdfstring{$q$}{q}-analogue}

In \cite{Lusztig}, Lusztig defined a $q$-analogue of the Kostant partition function, as follows: if $\alpha$ is an element of the type-$\mathrm{A}_{n - 1}$ root lattice inside $\ZZ^n$ then
\[
\kpf_{n - 1}(\alpha; q) \defeq \sum_{k} n_k(\alpha) q^k
\]
where $n_k(\alpha)$ is the number of partitions of the vector $\alpha$ using exactly $k$ positive roots.  This $q$-analogue appeared in Lusztig's proof that the {\em Kostka--Foulkes polynomials}, a $q$-analogue of the Kostka numbers, are polynomials with coefficients in $\NN$.

Under the correspondence between vector partitions and instances of the game, we have that its associated weight $k$ can be written as \[
k = \sum_{j = 2}^n\sum_{i = 1}^{j - 1} c_{ij},
\]
where the $c_{ij}$ are the numbers appearing in \eqref{eq:root as sum}.  Thus, for example, one can compute that
$\kpf_{n}((1, 1, -1, -1); q) = 2q^2 + 2q^3 + q^4$ by directly computing for each of the five plays of the game in Example~\ref{eg:11-1} the various values $c_{ij}$ and adding them up.  Moreover, since $\sum_{i = 1}^{j - 1} c_{ij} = \beta^{(j)} - a_j$ (by the definition of the game) and $\sum_{j = 1}^n a_j = 0$ (because $\alpha$ belongs to a type-A root lattice), it further follows that the weight $k$ of a single instance
\[
\es = \beta^{(0)} \overto{\alpha_1} \beta^{(1)} \overto{\alpha_2} \cdots \overto{\alpha_n} \beta^{(n)} = (0, \ldots, 0)
\]
of the game is $\sum_j \beta^{(j)}_j$, i.e., it is the sum of the values of the last entries of each of the positions visited.  Tracing this through the various arguments in Section~\ref{sec:results}, we see that everything carries over in the simplest possible way: writing $\G_\alpha(\beta; q)$ for the generating polynomial of sequences of moves with respect to $\alpha$ that terminate at $\beta$, and $\PPP_\alpha(\lambda; q) \defeq \sum_{\gamma \in \Perm(\lambda)} \G_\alpha(\gamma; q)$, and noting that $|\lambda| - |\nu|$ is the size of the part of $\lambda$ that is removed to get $\nu$, we have the recurrence
\[
\PPP_{\alpha}(\lambda; q) = \sum_{\mu} \PPP_{\alpha}(\mu; q) \cdot \sum_{\nu \in \Del(\lambda)} \frac{1}{A_\nu} \prod_{i = 0}^{\ell - 1} \big( M_{\mu_{\ell - i}}(\nu) - i \big) \cdot q^{|\lambda| - |\nu|}.
\]
As in the Section~\ref{sec:complexity}, this allows the computation of $\kpf_{n - 1}(\alpha; q)$ using many fewer states than a na\"\i ve recurrence. The formula above can also be rephrased into a non-recursive expression for $\kpf_{n - 1}(\alpha; q)$ giving an analogue of Corollary~\ref{cor:iterating main prop}.

\section{Final remarks and questions}
\label{sec:final}

\subsection{Equivalent combinatorial models: vector partitions, games, Tesler matrices, integer flows, and multiplex juggling sequences} \label{sec:equiv combi models}

As mentioned several times above, there are numerous combinatorial models for vector partitions in type~A.  In this section, we illustrate these models and the translations between them.

For $1 \leq i < j \leq n$, let $\alpha_{ij} \defeq e_i - e_j$ be a positive root of type $\mathrm{A}_{n - 1}$.  With this notation, we have (for example) that the vector partitions of the vector $(1, 1, -1, -1)$ are
\[
\alpha_{14} + \alpha_{23}, \qquad
\alpha_{13} + \alpha_{24}, \qquad
\alpha_{13} + \alpha_{23} + \alpha_{34}, \qquad
\alpha_{12} + \alpha_{23} + \alpha_{24}, \qquand
\alpha_{12} + 2\alpha_{23} + \alpha_{34}.
\]

As described in Section~\ref{sec:results}, the translation between partitions of $\alpha = (a_1, \ldots, a_n)$ and games played with respect to the vector $\alpha$ ending at $\beta = (0^n)$ is that the coefficient of $\alpha_{ij}$ in the vector partition is the amount by which the $i$th coordinate decreases at step $j$ of the corresponding game.  So the five games corresponding to the vector partitions above are respectively
\begin{align*}
& \es \overto{1} (1) \overto{1} (1, 1) \overto{-1} (1, 0, 0) \overto{-1} (0, 0, 0, 0), \\
& \es \overto{1} (1) \overto{1} (1, 1) \overto{-1} (0, 1, 0) \overto{-1} (0, 0, 0, 0), \\
& \es \overto{1} (1) \overto{1} (1, 1) \overto{-1} (0, 0, 1) \overto{-1} (0, 0, 0, 0), \\
& \es \overto{1} (1) \overto{1} (0, 2) \overto{-1} (0, 1, 0) \overto{-1} (0, 0, 0, 0), \qquand \\ 
& \es \overto{1} (1) \overto{1} (0, 2) \overto{-1} (0, 0, 1) \overto{-1} (0, 0, 0, 0).
\end{align*}
Equivalently, by omitting the final step of the game, we have that $\kpf_{n - 1}(\alpha)$ is equal to the total number of games that can be played with respect to the vector $(a_1, \ldots, a_{n - 1})$, allowing all possible final positions $\beta \in \NN^{n - 1}$.

An $n \times n$ \defn{Tesler matrix} $M$ is an upper-triangular nonnegative integer matrix with the following property: for each $i \in [n]$, the \defn{hook sum} $
M_{i, i} + M_{i, i + 1} + \dots + M_{i, n} - (
M_{1, i} + M_{2, i} + \dots + M_{i - 1, i})$ is equal to $1$.  More generally, for $\alpha \in \ZZ^n$, a \defn{generalized Tesler matrix} with \defn{hook sums} $\alpha = (a_1, \ldots, a_n)$ is an $n \times n$ upper-triangular nonnegative integer matrix such that
\[
M_{i, i} + M_{i, i + 1} + \dots + M_{i, n} - (
M_{1, i} + M_{2, i} + \dots + M_{i - 1, i}) = a_i
\]
for $i \in [n]$.
For example, the five generalized Tesler matrices with hook sums $(1, 1, -1)$ are 
\[
\pmat{1 & 0 & 0 \\ & 0 & 1 \\ & & 0}, \qquad 
\pmat{0 & 0 & 1 \\ & 1 & 0 \\ & & 0}, \qquad 
\pmat{0 & 0 & 1 \\ & 0 & 1 \\ & & 1}, \qquad
\pmat{0 & 1 & 0 \\ & 1 & 1 \\ & & 0}, \qquand 
\pmat{0 & 1 & 0 \\ & 0 & 2 \\ & & 1}.
\]
Both types of Tesler matrices appear in the study of the space of diagonal harmonics (e.g., see \cite{Haglund,GarsiaHaglund,GorskyNegut,WilsonTesler}). The generalized Tesler matrices with diagonal $\beta$ and hook sums $\alpha$ are in bijection with instances of the game played with respect to $\alpha$ that end at position $\beta$.  In this correspondence, the entry $M_{ij}$ with $i < j$ is equal to the amount $c_{ij}$ by which entry $i$ decreases at move $j$ of the game.  For example, the five generalized Tesler matrices just above correspond (in order) to the five instances of the game in the previous paragraph with final step omitted.  Consequently, for $\alpha = (a_1, \ldots, a_n)$ and $\beta = (0^n)$, the vector partitions of $\alpha$ correspond to the Tesler matrices with hook sums $(a_1, \ldots, a_{n - 1})$ and arbitrary diagonal; in this correspondence, the coefficient $\alpha_{ij}$ in the vector partition is the Tesler matrix entry $M_{ij}$ if $j < n$, or is the entry $M_{ii}$ if $j = n$.

In \cite{BHHMS}, the authors defined a combinatorial model for vector partitions in terms of \defn{multiplex juggling}.  In this model, there is a sequence of \defn{hands} numbered $1, 2, \ldots$ from the bottom, with hand $i$ initially holding $a_i$ balls, including the possibility of \defn{negative balls} that annihilate a ball caught later in the same hand.  (In \cite{BHHMS}, these were called \emph{magic} balls.)  At step $i$, hand $i$ throws any balls it contains to larger-numbered hands.  The authors of \cite{BHHMS} express the resulting dynamics in terms of sequences of certain kinds of partitions (which we omit) and by figures of the following form, that we describe next:
\begin{center}
    \begin{tikzpicture}
\node at (-.3, -.8) {\footnotesize $1$};
\node at (-.3, -.3) {\footnotesize$2$};
\node at (-.3, .2) {\footnotesize$3$};
\node at (-.3, .7) {\footnotesize$4$};
\draw (0,-1.25) -- (0,1);
\draw (0, -1.0) -- (0.7, -1.0) -- (1.0, -0.7);
\fill (0.2,-0.8) circle (3pt);
\draw (0, -0.5) -- (0.7, -0.5) -- (1.0, -0.2);
\fill (0.2,-0.3) circle (3pt);
\draw (0, 0.0) -- (0.7, 0.0) -- (1.0, 0.3);
\draw (0.2, 0.2) circle (3pt);
\draw (0, 0.5) -- (0.7, 0.5) -- (1.0, 0.8);
\draw (0.2,0.7) circle (3pt);
%\draw (0.7, -2.0) node {$\langle1, 1, -1, -1\rangle$};
%%%
\draw[->] (1.3,0) -- (1.8,0);
%%%
\node at (2.2, -.8) {\footnotesize $2$};
\node at (2.2, -.3) {\footnotesize$3$};
\node at (2.2, .2) {\footnotesize$4$};
\node at (2.2, .7) {\footnotesize$5$};
\draw (2.5,-1.25) -- (2.5,1);
\draw (2.5, -1.0) -- (3.2, -1.0) -- (3.5, -0.7);
\fill (2.7,-0.8) circle (3pt);
\draw (2.5, -0.5) -- (3.2, -0.5) -- (3.5, -0.2);
\draw (2.7,-0.3) circle (3pt);
\draw (2.5, 0.0) -- (3.2, 0.0) -- (3.5, 0.3);
\draw[densely dotted] (2.7,0.2) circle (3pt);
\draw (2.5, 0.5) -- (3.2, 0.5) -- (3.5, 0.8);
%\draw (3.0, -2.0) node {$\langle3, 0, -1\rangle$};
%%%
\draw[->] (3.8,0) -- (4.2,0);
%%%
\node at (4.6, -.8) {\footnotesize $3$};
\node at (4.6, -.3) {\footnotesize$4$};
\node at (4.6, .2) {\footnotesize$5$};
\node at (4.6, .7) {\footnotesize$6$};
\draw (5,-1.25) -- (5,1);
\draw (5, -1.0) -- (5.7, -1.0) -- (6, -0.7);
\draw[densely dotted] (5.2,-0.8) circle (3pt);
\draw (5, -0.5) -- (5.7, -0.5) -- (6, -0.2);
\draw (5, 0.0) -- (5.7, 0.0) -- (6, 0.3);
%\fill (4.8,0.2) circle (3pt);
\draw (5, 0.5) -- (5.7, 0.5) -- (6, 0.8);
%\draw (5.3, -2.0) node {$\langle1, 0, 1\rangle$};
% %%%
% \draw[->] (5.9,0) -- (6.4,0);
% %%%
% \draw (6.9,-1.25) -- (6.9,1);
% \draw (6.9, -1.0) -- (7.6, -1.0) -- (7.9, -0.7);
% %\fill (7.1,-0.8) circle (3pt);
% \draw (6.9, -0.5) -- (7.6, -0.5) -- (7.9, -0.2);
% %\fill (7.1,-0.3) circle (3pt);
% \draw (6.9, 0.0) -- (7.6, 0.0) -- (7.9, 0.3);
% \draw (6.9, 0.5) -- (7.6, 0.5) -- (7.9, 0.8);
% %\draw (7.6, -2.0) node {$\langle1, 1\rangle$};
\end{tikzpicture}
\end{center}
In this figure, initially hand $1$ is at the bottom, hand $2$ just above it, and so on, and the initial configuration of balls is $(1, 1, -1, -1, 0, 0, \ldots)$ with balls represented as filled circles ($\bullet$) and negative balls represented by empty circles ($\circ$).  In the first step, the ball in hand $1$ is thrown to hand $4$, resulting in an annihilation (represented by the dotted ball \begin{tikzpicture} \draw[densely dotted] (0, 0) circle (3pt); \end{tikzpicture} in the second panel); the role of hand $1$ now being finished, the second panel shows hands $2$ through $5$.  In the second step, the ball in hand $2$ is thrown to hand $3$, resulting in a subsequent annihilation; the third panel shows hands $3$ through $6$.  This particular instance of juggling corresponds to the vector partition $\alpha_{14} + \alpha_{23}$ of $\alpha = (1, 1, -1, -1)$.  The other four vector partitions of $\alpha$ are given by the following four figures:
\begin{center}
%%%%%%%%%%%%%%%%%%%%% 2
\begin{tikzpicture}
\draw (0,-1.25) -- (0,1);
\draw (0, -1.0) -- (0.7, -1.0) -- (1.0, -0.7);
\fill (0.2,-0.8) circle (3pt);
\draw (0, -0.5) -- (0.7, -0.5) -- (1.0, -0.2);
\fill (0.2,-0.3) circle (3pt);
\draw (0, 0.0) -- (0.7, 0.0) -- (1.0, 0.3);
\draw (0.2, 0.2) circle (3pt);
\draw (0, 0.5) -- (0.7, 0.5) -- (1.0, 0.8);
\draw (0.2,0.7) circle (3pt);
%\draw (0.7, -2.0) node {$\langle1, 1, -1, -1\rangle$};
%%%
\draw[->] (1.3,0) -- (1.8,0);
%%%
\draw (2.3,-1.25) -- (2.3,1);
\draw (2.3, -1.0) -- (3.0, -1.0) -- (3.3, -0.7);
\fill (2.5,-0.8) circle (3pt);
\draw (2.3, -0.5) -- (3.0, -0.5) -- (3.3, -0.2);
\draw[densely dotted] (2.5, -0.3) circle (3pt);
\draw (2.3, 0.0) -- (3.0, 0.0) -- (3.3, 0.3);
\draw (2.5, 0.2) circle (3pt);
\draw (2.3, 0.5) -- (3.0, 0.5) -- (3.3, 0.8);
%\draw (3.0, -2.0) node {$\langle3, 0, -1\rangle$};
%%%
\draw[->] (3.6,0) -- (4.1,0);
%%%
\draw (4.6,-1.25) -- (4.6,1);
\draw (4.6, -1.0) -- (5.3, -1.0) -- (5.6, -0.7);
\draw (4.6, -0.5) -- (5.3, -0.5) -- (5.6, -0.2);
\draw[densely dotted] (4.8, -0.3) circle (3pt);
\draw (4.6, 0.0) -- (5.3, 0.0) -- (5.6, 0.3);
\draw (4.6, 0.5) -- (5.3, 0.5) -- (5.6, 0.8);
%\draw (5.3, -2.0) node {$\langle1, 0, 1\rangle$};
% %%%
% \draw[->] (5.9,0) -- (6.4,0);
% %%%
% \draw (6.9,-1.25) -- (6.9,1);
% \draw (6.9, -1.0) -- (7.6, -1.0) -- (7.9, -0.7);
% \draw (6.9, -0.5) -- (7.6, -0.5) -- (7.9, -0.2);
% \draw (6.9, 0.0) -- (7.6, 0.0) -- (7.9, 0.3);
% \draw (6.9, 0.5) -- (7.6, 0.5) -- (7.9, 0.8);
% %\draw (7.6, -2.0) node {$\langle1, 1\rangle$};
\draw (2.7, -1.6) node {$\alpha_{13} + \alpha_{24}$};
\end{tikzpicture}
%%%%%%%%%%%%%%%%%%%%% 3
\hfill
\begin{tikzpicture}
\draw (0,-1.25) -- (0,1);
\draw (0, -1.0) -- (0.7, -1.0) -- (1.0, -0.7);
\fill (0.2,-0.8) circle (3pt);
\draw (0, -0.5) -- (0.7, -0.5) -- (1.0, -0.2);
\fill (0.2,-0.3) circle (3pt);
\draw (0, 0.0) -- (0.7, 0.0) -- (1.0, 0.3);
\draw (0.2, 0.2) circle (3pt);
\draw (0, 0.5) -- (0.7, 0.5) -- (1.0, 0.8);
\draw (0.2,0.7) circle (3pt);
%\draw (0.7, -2.0) node {$\langle1, 1, -1, -1\rangle$};
%%%
\draw[->] (1.3,0) -- (1.8,0);
%%%
\draw (2.3,-1.25) -- (2.3,1);
\draw (2.3, -1.0) -- (3.0, -1.0) -- (3.3, -0.7);
\fill (2.5,-0.8) circle (3pt);
\draw (2.3, -0.5) -- (3.0, -0.5) -- (3.3, -0.2);
\draw[densely dotted] (2.5, -0.3) circle (3pt);
\draw (2.3, 0.0) -- (3.0, 0.0) -- (3.3, 0.3);
\draw (2.5, 0.2) circle (3pt);
\draw (2.3, 0.5) -- (3.0, 0.5) -- (3.3, 0.8);
%\draw (3.0, -2.0) node {$\langle3, 0, -1\rangle$};
%%%
\draw[->] (3.6,0) -- (4.1,0);
%%%
\draw (4.6,-1.25) -- (4.6,1);
\draw (4.6, -1.0) -- (5.3, -1.0) -- (5.6, -0.7);
\fill (4.8,-0.8) circle (3pt);
\draw (4.6, -0.5) -- (5.3, -0.5) -- (5.6, -0.2);
\draw (4.8, -0.3) circle (3pt);
\draw (4.6, 0.0) -- (5.3, 0.0) -- (5.6, 0.3);
\draw (4.6, 0.5) -- (5.3, 0.5) -- (5.6, 0.8);
%\draw (5.3, -2.0) node {$\langle1, 0, 1\rangle$};
%%%
\draw[->] (5.9,0) -- (6.4,0);
%%%
\draw (6.9,-1.25) -- (6.9,1);
\draw (6.9, -1.0) -- (7.6, -1.0) -- (7.9, -0.7);
\draw[densely dotted] (7.1,-0.8) circle (3pt);
\draw (6.9, -0.5) -- (7.6, -0.5) -- (7.9, -0.2);
\draw (6.9, 0.0) -- (7.6, 0.0) -- (7.9, 0.3);
\draw (6.9, 0.5) -- (7.6, 0.5) -- (7.9, 0.8);
%\draw (7.6, -2.0) node {$\langle1, 1\rangle$};
\draw (3.85, -1.6) node {$\alpha_{13} + \alpha_{23} + \alpha_{34}$};
\end{tikzpicture}

\bigskip

%%%%%%%%%%%%%%%%%%%%% 4
\begin{tikzpicture}
\draw (0,-1.25) -- (0,1);
\draw (0, -1.0) -- (0.7, -1.0) -- (1.0, -0.7);
\fill (0.2,-0.8) circle (3pt);
\draw (0, -0.5) -- (0.7, -0.5) -- (1.0, -0.2);
\fill (0.2,-0.3) circle (3pt);
\draw (0, 0.0) -- (0.7, 0.0) -- (1.0, 0.3);
\draw (0.2, 0.2) circle (3pt);
\draw (0, 0.5) -- (0.7, 0.5) -- (1.0, 0.8);
\draw (0.2,0.7) circle (3pt);
%\draw (0.7, -2.0) node {$\langle1, 1, -1, -1\rangle$};
%%%
\draw[->] (1.3,0) -- (1.8,0);
%%%
\draw (2.3,-1.25) -- (2.3,1);
\draw (2.3, -1.0) -- (3.0, -1.0) -- (3.3, -0.7);
\fill (2.5,-0.8) circle (3pt);
\fill (2.8,-0.8) circle (3pt);
\draw (2.3, -0.5) -- (3.0, -0.5) -- (3.3, -0.2);
\draw (2.5, -0.3) circle (3pt);
\draw (2.3, 0.0) -- (3.0, 0.0) -- (3.3, 0.3);
\draw (2.5,0.2) circle (3pt);
\draw (2.3, 0.5) -- (3.0, 0.5) -- (3.3, 0.8);
%\draw (3.0, -2.0) node {$\langle3, 0, -1\rangle$};
%%%
\draw[->] (3.6,0) -- (4.1,0);
%%%
\draw (4.6,-1.25) -- (4.6,1);
\draw (4.6, -1.0) -- (5.3, -1.0) -- (5.6, -0.7);
\draw[densely dotted] (4.8,-0.8) circle (3pt);
\draw (4.6, -0.5) -- (5.3, -0.5) -- (5.6, -0.2);
\draw[densely dotted] (4.8, -0.3) circle (3pt);
\draw (4.6, 0.0) -- (5.3, 0.0) -- (5.6, 0.3);
\draw (4.6, 0.5) -- (5.3, 0.5) -- (5.6, 0.8);
%\draw (5.3, -2.0) node {$\langle1, 0, 1\rangle$};
% %%%
% \draw[->] (5.9,0) -- (6.4,0);
% %%%
% \draw (6.9,-1.25) -- (6.9,1);
% \draw (6.9, -1.0) -- (7.6, -1.0) -- (7.9, -0.7);
% \fill (7.1,-0.8) circle (3pt);
% \draw (6.9, -0.5) -- (7.6, -0.5) -- (7.9, -0.2);
% \fill (7.1,-0.3) circle (3pt);
% \draw (6.9, 0.0) -- (7.6, 0.0) -- (7.9, 0.3);
% \draw (6.9, 0.5) -- (7.6, 0.5) -- (7.9, 0.8);
% %\draw (7.6, -2.0) node {$\langle1, 1\rangle$};
\draw (2.7, -1.6) node {$\alpha_{12} + \alpha_{23} + \alpha_{24}$};
\end{tikzpicture}
%%%%%%%%%%%%%%%%%%%%% 5
\hfill
\begin{tikzpicture}
\draw (0,-1.25) -- (0,1);
\draw (0, -1.0) -- (0.7, -1.0) -- (1.0, -0.7);
\fill (0.2,-0.8) circle (3pt);
\draw (0, -0.5) -- (0.7, -0.5) -- (1.0, -0.2);
\fill (0.2,-0.3) circle (3pt);
\draw (0, 0.0) -- (0.7, 0.0) -- (1.0, 0.3);
\draw (0.2, 0.2) circle (3pt);
\draw (0, 0.5) -- (0.7, 0.5) -- (1.0, 0.8);
\draw (0.2,0.7) circle (3pt);
%\draw (0.7, -2.0) node {$\langle1, 1, -1, -1\rangle$};
%%%
\draw[->] (1.3,0) -- (1.8,0);
%%%
\draw (2.3,-1.25) -- (2.3,1);
\draw (2.3, -1.0) -- (3.0, -1.0) -- (3.3, -0.7);
\fill (2.5,-0.8) circle (3pt);
\fill (2.8,-0.8) circle (3pt);
\draw (2.3, -0.5) -- (3.0, -0.5) -- (3.3, -0.2);
\draw (2.5, -0.3) circle (3pt);
\draw (2.3, 0.0) -- (3.0, 0.0) -- (3.3, 0.3);
\draw (2.5,0.2) circle (3pt);
\draw (2.3, 0.5) -- (3.0, 0.5) -- (3.3, 0.8);
%\draw (3.0, -2.0) node {$\langle3, 0, -1\rangle$};
%%%
\draw[->] (3.6,0) -- (4.1,0);
%%%
\draw (4.6,-1.25) -- (4.6,1);
\draw (4.6, -1.0) -- (5.3, -1.0) -- (5.6, -0.7);
\fill (4.8,-0.8) circle (3pt);
\draw[densely dotted] (5.1,-0.8) circle (3pt);
\draw (4.6, -0.5) -- (5.3, -0.5) -- (5.6, -0.2);
\draw (4.8,-0.3) circle (3pt);
\draw (4.6, 0.0) -- (5.3, 0.0) -- (5.6, 0.3);
\draw (4.6, 0.5) -- (5.3, 0.5) -- (5.6, 0.8);
%\draw (5.3, -2.0) node {$\langle1, 0, 1\rangle$};
%%%
\draw[->] (5.9,0) -- (6.4,0);
%%%
\draw (6.9,-1.25) -- (6.9,1);
\draw (6.9, -1.0) -- (7.6, -1.0) -- (7.9, -0.7);
\draw[densely dotted] (7.1,-0.8) circle (3pt);
\draw (6.9, -0.5) -- (7.6, -0.5) -- (7.9, -0.2);
\draw (6.9, 0.0) -- (7.6, 0.0) -- (7.9, 0.3);
\draw (6.9, 0.5) -- (7.6, 0.5) -- (7.9, 0.8);
%\draw (7.6, -2.0) node {$\langle1, 1\rangle$};
\draw (3.85, -1.6) node {$\alpha_{12} + 2\alpha_{23} + \alpha_{34}$};
\end{tikzpicture}
\end{center}
In the last two figures, corresponding to the partitions $\alpha_{12} + \alpha_{23} + \alpha_{24}$ and $\alpha_{12} + 2\alpha_{23} + \alpha_{34}$, we see the importance of the adjective ``multiplex'', as two balls are thrown simultaneously from a single hand (not necessarily to the same height).  One could further modify this model to incorporate a second vector $\beta$, giving a juggling model that corresponds to the values of $\G_\alpha(\beta)$, by allowing \defn{dropped} or \defn{held} balls that are not thrown from hand $i$ at step $i$ and remain there forever.  For example, the game \eqref{ex:game} would be encoded in the following diagram: 
\begin{center}
    \begin{tikzpicture}
\draw (0,-1.25) -- (0,1);
\draw (0, -1.0) -- (0.7, -1.0) -- (1.0, -0.7);
\fill (0.2,-0.8) circle (3pt);
\fill (0.5,-0.8) circle (3pt);
\draw (0, -0.5) -- (0.7, -0.5) -- (1.0, -0.2);
\fill (0.2,-0.3) circle (3pt);
\draw (0, 0.0) -- (0.7, 0.0) -- (1.0, 0.3);
\fill (0.2, 0.2) circle (3pt);
\draw (0, 0.5) -- (0.7, 0.5) -- (1.0, 0.8);
\draw (0.2,0.7) circle (3pt);
%\draw (0.7, -2.0) node {$\langle1, 1, -1, -1\rangle$};
%%%
\draw[->] (1.3,0) -- (1.8,0);
%%%
\draw (2.3,-1.75) -- (2.3,1);
\draw[blue] (2.3, -1.5) -- (3.0, -1.5) -- (3.3, -1.2);
\draw (2.3, -1.0) -- (3.0, -1.0) -- (3.3, -0.7);
\fill (2.5,-0.8) circle (3pt);
\fill (2.8,-0.8) circle (3pt);
\draw (2.3, -0.5) -- (3.0, -0.5) -- (3.3, -0.2);
\fill (2.5,-0.3) circle (3pt);
\fill (2.8,-0.3) circle (3pt);
\draw (2.3, 0.0) -- (3.0, 0.0) -- (3.3, 0.3);
\draw (2.5,0.2) circle (3pt);
\draw (2.3, 0.5) -- (3.0, 0.5) -- (3.3, 0.8);
%\draw (3.0, -2.0) node {$\langle3, 0, -1\rangle$};
%%%
\draw[->] (3.6,0) -- (4.1,0);
%%%
\draw (4.6,-2.25) -- (4.6,1);
\draw[blue] (4.6, -2.0) -- (5.3, -2.0) -- (5.6, -1.7);
\draw[blue] (4.6, -1.5) -- (5.3, -1.5) -- (5.6, -1.2);
\fill[blue] (4.8,-1.3) circle (3pt);
\draw (4.6, -1.0) -- (5.3, -1.0) -- (5.6, -0.7);
\fill (4.8,-0.8) circle (3pt);
\fill (5.1,-0.8) circle (3pt);
\fill (5.35,-0.67) circle (3pt);
\draw (4.6, -0.5) -- (5.3, -0.5) -- (5.6, -0.2);
\draw (4.8, -0.3) circle (3pt);
\draw (4.6, 0.0) -- (5.3, 0.0) -- (5.6, 0.3);
\draw (4.6, 0.5) -- (5.3, 0.5) -- (5.6, 0.8);
%%%
\draw[->] (5.9,0) -- (6.4,0);
%%%
\draw (6.9,-2.75) -- (6.9,1);
\draw[blue] (6.9, -2.5) -- (7.6, -2.5) -- (7.9, -2.2);
\draw[blue] (6.9, -2.0) -- (7.6, -2.0) -- (7.9, -1.7);
\fill[blue] (7.1,-1.8) circle (3pt);
\draw[blue] (6.9, -1.5) -- (7.6, -1.5) -- (7.9, -1.2);
\fill[blue] (7.1,-1.3) circle (3pt);
\draw (6.9, -1.0) -- (7.6, -1.0) -- (7.9, -0.7);
\draw[densely dotted] (7.1,-0.8) circle (3pt);
\fill (7.4,-0.8) circle (3pt);
\draw (6.9, -0.5) -- (7.6, -0.5) -- (7.9, -0.2);
%\fill (7.1,-0.3) circle (3pt);
\draw (6.9, 0.0) -- (7.6, 0.0) -- (7.9, 0.3);
\draw (6.9, 0.5) -- (7.6, 0.5) -- (7.9, 0.8);
%%%
\draw[->] (8.2,0) -- (8.7,0);
%%%
\draw (9.2,-3.25) -- (9.2,1);
\draw[blue] (9.2, -3) -- (9.9, -3) -- (10.2, -2.7);
\draw[blue] (9.2, -2.5) -- (9.9, -2.5) -- (10.2, -2.2);
\fill[blue] (9.4,-2.3) circle (3pt);
\draw[blue] (9.2, -2.0) -- (9.9, -2.0) -- (10.2, -1.7);
\fill[blue] (9.4,-1.8) circle (3pt);
\draw[blue] (9.2, -1.5) -- (9.9, -1.5) -- (10.2, -1.2);
\fill[blue] (9.4,-1.3) circle (3pt);
\draw (9.2, -1.0) -- (9.9, -1.0) -- (10.2, -0.7);
\draw (9.2, -0.5) -- (9.9, -0.5) -- (10.2, -0.2);
%\fill (9.4,-0.3) circle (3pt);
\draw (9.2, 0.0) -- (9.9, 0.0) -- (10.2, 0.3);
\draw (9.2, 0.5) -- (9.9, 0.5) -- (10.2, 0.8);

\draw[dashed] (-0.15, -1.1) -- (1.15, -1.1)
              (2.15, -1.1) -- (3.45, -1.1)  (4.45, -1.1) -- (5.75, -1.1)
              (6.75, -1.1) -- (8.05, -1.1)
              (9.05, -1.1) -- (10.35, -1.1);
\end{tikzpicture}
\end{center}%

Here, unlike in the figures above, we continue to display the hands that have thrown balls (in blue, below the dashed line).  One ball is held in (i.e., not thrown from) hands $2$, $3$, and $4$, corresponding to $\beta = (0, 1, 1, 1)$.

For $\alpha$ an element of the root lattice of type   $\mathrm{A}_{n - 1}$ (i.e., an element of $\ZZ^n$ with coordinate sum $0$), \defn{the flow polytope} $\FFF_n(\alpha)$ of the complete graph on $n$ vertices of \defn{net flow} $\alpha$ is defined as follows: label the Cartesian coordinates on $\RR^{\binom{n}{2}}$ by $\{x_{ij} \mid 1 \leq i < j \leq n\}$.  Then $\FFF_n(\alpha)$ consists of all points $x \in \RR_{\geq 0}^{\binom{n}{2}}$ such that 
\[
a_i = \sum_{j = i + 1}^n x_{ij} - \sum_{j= 1}^{i - 1} x_{ji}.
\]
The \defn{CRY polytope} mentioned in Section~\ref{ssec:CRY} is precisely $\FFF_n(1,0,\ldots,0,-1)$. The integer points of $\FFF_n(\alpha)$ are in bijection with vector partitions of $\alpha$, where the coefficient of the positive root $\alpha_{ij}$ in the vector partition is precisely the coordinate $x_{ij}$ of the flow (from vertex $i$ to vertex $j$ in the graph), and so also with appropriate instances of the game and of Tesler matrices.  For example, the five integer points in $\FFF_4(1, 1, -1, 1)$ are given by the five flows

\begin{center}
\begin{tikzpicture}[scale=0.8,
    dot/.style={circle, fill=black, inner sep=0pt, minimum size=5pt, draw=black},
    label red/.style={text=red, font=\large},
    label blue/.style={text=blue, font=\large, inner sep=2pt}
]

    \node[dot, label={below:\color{red}$1$}] (N0) at (0,0) {};
    \node[dot, label={below:\color{red}$1$}] (N1) at (1,0) {};
    \node[dot, label={below:\hspace{-.1in}\color{red}$-1$}] (N2) at (2,0) {};
    \node[dot, label={below:\hspace{-.1in}\color{red}$-1$}] (N3) at (3,0) {};

    % Straight bottom lines with labels
    \path[-] (N0) edge node[label blue] {$0$} (N1);
    \path[-] (N1) edge node[label blue] {$1$} (N2);
    \path[-] (N2) edge node[label blue] {$0$} (N3);

    % Curved upper paths
    % f02
    \path[-] (N0) edge[bend left=45] node[label blue, pos=0.5] {$0$} (N2);
    
    % f13
    \path[-] (N1) edge[bend left=45] node[label blue, pos=0.5] {$0$} (N3);
                  
    % f03 (the highest arc)
    \path[-] (N0) edge[bend left=60] node[label blue] {$1$} (N3);

\end{tikzpicture}
\raisebox{18pt}{\!\!,} 
\begin{tikzpicture}[scale=0.8,
    dot/.style={circle, fill=black, inner sep=0pt, minimum size=5pt, draw=black},
    label red/.style={text=red, font=\large},
    label blue/.style={text=blue, font=\large, inner sep=2pt}
]

    \node[dot, label={below:\color{red}$1$}] (N0) at (0,0) {};
    \node[dot, label={below:\color{red}$1$}] (N1) at (1,0) {};
    \node[dot, label={below:\hspace{-.1in}\color{red}$-1$}] (N2) at (2,0) {};
    \node[dot, label={below:\hspace{-.1in}\color{red}$-1$}] (N3) at (3,0) {};

    % Straight bottom lines with labels
    \path[-] (N0) edge node[label blue] {$0$} (N1);
    \path[-] (N1) edge node[label blue] {$0$} (N2);
    \path[-] (N2) edge node[label blue] {$0$} (N3);

    % Curved upper paths
    % f02
    \path[-] (N0) edge[bend left=45] node[label blue, pos=0.5] {$1$} (N2);
    
    % f13
    \path[-] (N1) edge[bend left=45] node[label blue, pos=0.5] {$1$} (N3);
                  
    % f03 (the highest arc)
    \path[-] (N0) edge[bend left=60] node[label blue] {$0$} (N3);

\end{tikzpicture}
\raisebox{18pt}{\!\!,} 
\begin{tikzpicture}[scale=0.8,
    dot/.style={circle, fill=black, inner sep=0pt, minimum size=5pt, draw=black},
    label red/.style={text=red, font=\large},
    label blue/.style={text=blue, font=\large, inner sep=2pt}
]

    \node[dot, label={below:\color{red}$1$}] (N0) at (0,0) {};
    \node[dot, label={below:\color{red}$1$}] (N1) at (1,0) {};
    \node[dot, label={below:\hspace{-.1in}\color{red}$-1$}] (N2) at (2,0) {};
    \node[dot, label={below:\hspace{-.1in}\color{red}$-1$}] (N3) at (3,0) {};

    % Straight bottom lines with labels
    \path[-] (N0) edge node[label blue] {$1$} (N1);
    \path[-] (N1) edge node[label blue] {$1$} (N2);
    \path[-] (N2) edge node[label blue] {$0$} (N3);

    % Curved upper paths
    % f02
    \path[-] (N0) edge[bend left=45] node[label blue, pos=0.5] {$0$} (N2);
    
    % f13
    \path[-] (N1) edge[bend left=45] node[label blue, pos=0.5] {$1$} (N3);
                  
    % f03 (the highest arc)
    \path[-] (N0) edge[bend left=60] node[label blue] {$0$} (N3);

\end{tikzpicture}
\raisebox{18pt}{\!\!,} 
\begin{tikzpicture}[scale=0.8,
    dot/.style={circle, fill=black, inner sep=0pt, minimum size=5pt, draw=black},
    label red/.style={text=red, font=\large},
    label blue/.style={text=blue, font=\large, inner sep=2pt}
]

    \node[dot, label={below:\color{red}$1$}] (N0) at (0,0) {};
    \node[dot, label={below:\color{red}$1$}] (N1) at (1,0) {};
    \node[dot, label={below:\hspace{-.1in}\color{red}$-1$}] (N2) at (2,0) {};
    \node[dot, label={below:\hspace{-.1in}\color{red}$-1$}] (N3) at (3,0) {};

    % Straight bottom lines with labels
    \path[-] (N0) edge node[label blue] {$0$} (N1);
    \path[-] (N1) edge node[label blue] {$1$} (N2);
    \path[-] (N2) edge node[label blue] {$1$} (N3);

    % Curved upper paths
    % f02
    \path[-] (N0) edge[bend left=45] node[label blue, pos=0.5] {$1$} (N2);
    
    % f13
    \path[-] (N1) edge[bend left=45] node[label blue, pos=0.5] {$0$} (N3);
                  
    % f03 (the highest arc)
    \path[-] (N0) edge[bend left=60] node[label blue] {$0$} (N3);

\end{tikzpicture}
\raisebox{18pt}{\!\!, and} 
\begin{tikzpicture}[scale=0.8,
    dot/.style={circle, fill=black, inner sep=0pt, minimum size=5pt, draw=black},
    label red/.style={text=red, font=\large},
    label blue/.style={text=blue, font=\large, inner sep=2pt}
]

    \node[dot, label={below:\color{red}$1$}] (N0) at (0,0) {};
    \node[dot, label={below:\color{red}$1$}] (N1) at (1,0) {};
    \node[dot, label={below:\hspace{-.1in}\color{red}$-1$}] (N2) at (2,0) {};
    \node[dot, label={below:\hspace{-.1in}\color{red}$-1$}] (N3) at (3,0) {};

    % Straight bottom lines with labels
    \path[-] (N0) edge node[label blue] {$1$} (N1);
    \path[-] (N1) edge node[label blue] {$2$} (N2);
    \path[-] (N2) edge node[label blue] {$1$} (N3);

    % Curved upper paths
    % f02
    \path[-] (N0) edge[bend left=45] node[label blue, pos=0.5] {$0$} (N2);
    
    % f13
    \path[-] (N1) edge[bend left=45] node[label blue, pos=0.5] {$0$} (N3);
                  
    % f03 (the highest arc)
    \path[-] (N0) edge[bend left=60] node[label blue] {$0$} (N3);

\end{tikzpicture}
\raisebox{18pt}{\!\!,} 
\end{center}
which (with an appropriate choice of coordinate order for $\RR^{\binom{4}{2}}$) can be written as
\[
(0, 0, 1; 1, 0; 0), \quad
(0, 1, 0; 0, 1; 0), \quad
(1, 0, 0; 1, 1; 0), \quad
(0, 1, 0; 1, 0; 1),  \quad
\text{ and } \quad
(1, 0, 0; 2, 0; 1).
\]

\begin{remark} \label{rem:reflexive case}
A polytope $P$ is \defn{integral} if its vertices have integer coordinates. An integral polytope $P$  is \defn{reflexive} if the origin is in the interior and the polar dual polytope of $P$ is also integral. Reflexive polytopes are of interest in toric and symplectic geometry \cite{Batyrev} and polyhedral geometry \cite{BraunDavis}; there are only a finite number of such polytopes in each dimension \cite{LagariasZiegler}, and they are characterized by the palindromicity of the coefficients of their $h^*$-polynomials \cite{Hibi}. There is a simple characterization of the reflexive flow polytope of a connected directed acyclic graph, namely, the flow polytope of the graph with the netflow obtained by having a unit flow on each edge \cite[Prop.~2.7]{AltmanHille}. This gives a systematic way to construct reflexive polytopes of arbitrary dimension that are flow polytopes of graphs\cite{ANSW}.  For the case of the complete graph, this construction yields the netflow $2\rho$ and so $\mathcal{F}_n(2\rho)$ is reflexive. This gives some extra interest to the sequence of lattice points of $\mathcal{F}_n(2\rho)$ discussed in Section~\ref{case 2rho}. 
\end{remark}

\subsection{Other formulas for the Kostant partition function}

In this section, we list other known formulas to calculate the Kostant partition function from the literature with examples. 

The first relation is a well-known closed formula for the generating function of the Kostant partition functions. 

\begin{proposition} If $x_1, \ldots, x_n$ are complex numbers with $|x_1| < |x_2| < \dots < |x_n|$ then
    \begin{equation}
\sum_{\alpha} \kpf_{n-1}(\alpha) {\bf x}^{\alpha} \,=\, \prod_{1 \leq i<j \leq n} \frac{1}{1-x_ix_j^{-1}},   
\end{equation}
where ${\bf x}^{\alpha}\defeq x_1^{a_1}x_2^{a_2}\cdots x_{n}^{a_{n}}$.
\end{proposition}

In this formula, the power $(x_i x_j^{-1})^k$ chosen from each factor corresponds to the nonnegative integer flow $k$ on edge $(i, j)$ of the complete graph.

\begin{example}
To compute $\kpf_3(1,1,-1,-1) = 5$ from this formula,  for $1\leq i<j\leq 4$ we would expand each of the factors $\frac{1}{1 - x_i x_j^{-1}} = 1 + x_ix_{j}^{-1} + x_i^2 x_{j}^{-2} + \dots$ on the right as a convergent geometric series, and extract the coefficient of $x_1^1$, then extract the coefficient of $x_2^1$ from the result, etc.  In particular, one can form the monomial $x_1^1x_2^1x_3^{-1}x_4^{-1}$ as any of the following terms in the expanded product:
\begin{gather*}
(x_1 x_4^{-1})^1 (x_2 x_3^{-1})^1,  \quad
(x_1 x_3^{-1})^1 (x_2 x_4^{-1})^1, \quad
(x_1 x_3^{-1})^1 (x_2 x_3^{-1})^1 (x_3 x_4^{-1})^1, \\
(x_1 x_2^{-1})^1  (x_2 x_3^{-1})^1 (x_2 x_4^{-1})^1, 
\quad \text{and} \quad
(x_1 x_2^{-1})^1 (x_2 x_3^{-1})^2 (x_3 x_4^{-1})^1.
\end{gather*}
\end{example}

The next relation, due to Kostant \cite{Kostant}, is a recurrence relation for the partition function that is a consequence of his famous formula for weight multiplicities. We denote the identity permutation by $\iota$, for a permutation $w$, we denote its \defn{length} by $\ell(w)$, and we denote by $\rho(n)$ half the sum of all the type-$\mathrm{A}_{n - 1}$ positive roots. That is, $\rho(n) \defeq  \frac12 \sum_{1\leq i<j\leq n} e_i-e_j$.  

\begin{proposition}[{Kostant \cite[Eq. 1.1.6]{Kostant}}] \label{prop:Kost} We have
    \begin{equation} \label{eq:kost}
        \kpf_{n-1}(\mathbf{\alpha}) =  \sum_{w \in \Sym_{n}, w\neq \iota} (-1)^{\ell(w)+1} \kpf_{n-1}(\mathbf{\alpha} + w(\rho)-\rho),
    \end{equation}
   where $\rho=\rho(n)$ and $w(\rho)=(\rho_{w_1},\rho_{w_2},\ldots,\rho_{w_{n}})$. 
\end{proposition}

\begin{example} \label{ex:kpf running kostant}
For $\alpha=(1,1,-1,-1)$, we have that $\rho=\rho(4)=\frac12(3,1,-1,-3)$. The recurrence \eqref{eq:kost} gives 
\begin{align*}
\kpf_3(1,1,-1,-1) &\,=\, \kpf_3(1, 1, -2, 0) + \kpf_3(1, 0, 0, -1) - \kpf_3(1, -1, 0, 0) + {}\\
& \qquad + \kpf_3(0,2,-1,-1) - \kpf_3(0, 2, -2, 0) - \kpf_3(0,0,1,-1)\\
&\,=\, 2+4-1+2-1-1=5,
\end{align*}
where we only keep track of nonzero terms.
\end{example}

\subsection{The matrix considered by Chan--Robbins--Yuen}\label{sec:CRY-matrix}

In \cite[\S2]{CRY}, Chan--Robbins--Yuen refer to certain computations involving a matrix they call $M$, whose rows and columns are indexed by partitions of an integer $t$ and whose entries are precisely the numbers that appear in Theorem~\ref{thm:number of steps} in the case that $a = 0$.  They computed the characteristic polynomials of these matrices up to $t = 12$, and remarked that all are irreducible over $\QQ$ and have positive real roots.  On a computer cluster we extended both of these assertions up to $t=25$.

\subsection{The CRY index of a permutation}

In the case $\alpha = (t, 0, \ldots, 0, -t)$ of the CRY polytope, the compositions $\gamma$ that contribute a nonzero term in the Lidskii formula \eqref{eq: lidskii lattice points1} are precisely the $n!$ compositions $\gamma = (c_1, \ldots, c_n, c_{n + 1})$ of $\binom{n + 1}{2}$ such that $c_2 \leq n-1$, $c_3 \leq n-2$,\ldots, $c_{n}\leq 1$, and $c_{n + 1}=0$ \cite[Prop.~6.5]{LeakeMorales}.   Such compositions are in correspondence with permutations, as follows.  Interpret the tuple $(c_2,\ldots,c_n,c_{n+1})$ as a variant of {\em inversion table} of a permutation $w$ \cite[\S 1.3]{EC1}: $c_{k+1}$ counts the number of entries $r$ of $w$ to the right of $k$ satisfying $r>k$. The tuple $(c_2,\ldots,c_n,c_{n+1})$ determines $c_1=\binom{n+1}{2}-c_2-\cdots -c_{n+1}$ to obtain $\gamma(w)=(c_1,c_2,\ldots,c_{n+1})$. Thus, we can view $w\mapsto \kpf_{n}(\gamma(w)-\delta_{n+1})$ as a permutation statistic. We call this \defn{CRY index of the permutation} $w$ and denote it by $\CRY(w)$.

\begin{example}
For permutations of size $2$, we have that $\CRY(12)=\CRY(21)=1$. For permutations of size $3$, we have that 
\[
\CRY(123)=\CRY(213)=\CRY(231)=1, \quad \CRY(132)=\CRY(312)=\CRY(321)=2.
\]
For permutations of size $4$, we have that
\begin{align*}
\CRY(1234)&=\CRY(2134)=\CRY(2314)=\CRY(2341)=1,\\
\CRY(1324)&=\CRY(3124)=\CRY(3214)=\CRY(3241)=2,\\
\CRY(1342)&=\CRY(3142)=\CRY(3412)=\CRY(3421)=3,\\
\CRY(1243)&= \CRY(2143)=\CRY(2413) =\CRY(2431)=4,\\
\CRY(1423) &= \CRY(4123)=\CRY(4213)=\CRY(4231)=7,\quad \text{and} \\\CRY(1432)&=\CRY(4132)=\CRY(4312)=\CRY(4321)=10.
\end{align*}

\end{example}
 For the identity permutation $\iota=12\ldots n$, we have that $\gamma(\iota)=\delta_{n+1}$ and so $\CRY(\iota)=\kpf_n({\bf 0})=1$, while for the longest permutation $w_0 = n(n-1)\cdots21$ we have $\gamma(w_0)=(\binom{n+1}{2},0,\ldots,0)$ and so 
   \begin{align*}      
   \CRY(w_0) &= \kpf_{n}\left({\textstyle \binom{n}{2}},-n+1,-n+2,\ldots,-1\right) 
   =C_1\cdots C_{n-1},
   \end{align*}
where $C_i$ is the $i$th Catalan number \cite{zeilberger} (see Remark~\ref{rmk: vol CRY}). Here are two further empirical observations:
\begin{itemize}
\item  If two permutations differ only in the location of the entry $1$ in the permutation, they have the same value of the statistic.
\item  Consider the set of permutations that are the same except for the location of the entry $2$ in the permutation.  The value of the statistic on this set is an arithmetic progression, and the differences seem to be triangular numbers.  For example: 
\begin{align*}
\CRY(23451) & =1, &\CRY(32451)&=2, &\CRY(34251)&=3, &\CRY(34521)&=4,\\ %
\CRY(24351) &=4, &\CRY(42351)&=7, &\CRY(43251)&=10, &\CRY(43521)&=13,\\ 
\CRY(24531)&=10, &\CRY(42531)&=16, &\CRY(45231)&=22, &\CRY(45321)&=28,\\
\CRY(25341)&=25, &\CRY(52341)&=40, &\CRY(53241)&=55, &\CRY(53421)&=70,\\
\CRY(25431)&=56, &\CRY(52431)&=84, &\CRY(54231)&=112, &\CRY(54321)&=140.
\end{align*}   
\end{itemize}
Can one say more about this statistic?  A sufficiently good formula for $\CRY(w)$ would imply an interesting formula for the Ehrhart polynomial of the CRY polytope.

\section*{Acknowledgements}

 We thank  Pamela Harris, Cristian Lenart, Fr\'ederic Chapoton, and Nathan Williams for helpful comments and suggestions in preparation of this manuscript.

J. B. Lewis was supported in part by a gift from the Simons Foundation (MPS-TSM-00006960). A. H. Morales was partially supported by the NSERC Discovery grant RGPIN-2024-06246.
This research was enabled in part by support provided by CalculQu\'ebec \url{https://www.calculquebec.ca}  and the Digital Research Alliance of Canada \url{alliancecan.ca}.

\section*{AI disclosure}
For the computations in Section~\ref{sec: new terms}, we initially implemented the recurrence in Corollary~\ref{cor: main recurrence kpf} to compute $\kpf_n(\alpha)$ in {\tt Sage}.  We used {ChatGPT (GPT-6 Astra)} to translate the code to {\tt C++}, make it more efficient, and adapt it to run on a computer cluster.  The strategy in Section~\ref{ssec:CRY} (to combine the rewritten form \eqref{eq:product form} of our recurrence with the Lidskii formula in Theorem~\ref{thm:lidskii} in order to give an algorithm to compute $\kpf_n(t,0,\ldots,0,-t)$) was proposed by {ChatGPT}.  The remaining results are solely the work of the authors, and the text is entirely human-written.

\bibliographystyle{amsalpha}
\bibliography{bibliography}

\end{document}